\documentclass[11pt]{article}
\usepackage[margin=1in]{geometry}
\usepackage{amsmath,amssymb,amsthm,mathtools}
\usepackage{microtype}
\usepackage{setspace}
\usepackage[style=authoryear,natbib=true,maxcitenames=2,mincitenames=1,uniquelist=false,uniquename=false,maxbibnames=99]{biblatex}
\usepackage{tikz}
\usepackage{graphicx,booktabs}
\usepackage{xcolor}
\usetikzlibrary{arrows.meta,positioning,calc}
\usepackage{hyperref}
\hypersetup{hidelinks}

\newtheorem{theorem}{Theorem}
\newtheorem{proposition}[theorem]{Proposition}
\newtheorem{lemma}[theorem]{Lemma}

\newcommand{\E}{\mathbb E}
\newcommand{\Pp}{\mathbb P}
\newcommand{\Var}{\operatorname{Var}}
\newcommand{\rev}[1]{#1}

\title{
Worst-Case Mean Wait in GI/GI/1 Queues\\ Given Two Moments}

\author{Johan van Leeuwaarden}
\date{\today}

\begin{document}
\onehalfspacing
\maketitle

\begin{abstract}
We consider the largest possible mean waiting time in a GI/GI/1 queue given the first two moments of the interarrival and service times. Longstanding conjectures by Daley, Kreinin, and Trengove, subsequently investigated by Chen and Whitt, lead to a two-point construction for the worst case. We show that a three-point service-time distribution exceeds the conjectured bound while retaining the conjectured arrival distribution. Using Spitzer’s identity, we prove that retaining some variability among ordinary jobs can be more detrimental than concentrating all service-time variance in rare, exceptionally large jobs. 
The mean waiting time exceeds the conjectured bound by only a small margin, which helps explain why earlier numerical studies supported the conjecture. Determining the sharp upper bound and characterizing the worst-case distributions remain open problems.
\end{abstract}

\noindent\textbf{Area of review:} Stochastic Models.\\
\textbf{Subject classifications:} Queues: extremal waiting-time bounds; stochastic models: random-walk maxima; robust optimization: moment ambiguity.

\section{Introduction}

How large can the mean waiting time in a single-server queue become when only the first two moments of the interarrival and service times are known? This question goes back to the classical search for distribution-free queueing bounds. Daley, Kreinin, and Trengove studied a service distribution with an increasingly rare and large service time and derived its exact limiting contribution to the mean waiting time. They conjectured that no other service distribution can do worse. They also proposed a particular two-point interarrival-time distribution for the remaining problem with deterministic service. Chen and Whitt developed the resulting two-point candidate much further, designed effective algorithms for its evaluation, and searched extensively over competing two- and three-point distributions \citep{ChenWhittAlgorithms,ChenWhittNumerical,ChenWhittThreeTwo}.

There were good reasons to believe the conjecture. Rare large service times are naturally damaging in a queue because one exceptional job creates a long workload excursion, and the Daley construction turns this intuition into an exact order-one contribution. Chen and Whitt found strong numerical evidence for the resulting candidate, while their later work established the analogous endpoint structure for waiting-time cumulants of order at least two under bounded-support conditions \citep{ChenWhittCumulants}. Thus both computation and a closely related rigorous result pointed in the same direction. The mean, however, turns out to be more delicate.

We show that the joint candidate is not optimal. The counterexample keeps the conjectured arrival distribution and the rare large service time. The only change is that a small amount of service variance is kept near the usual service level. For one explicit choice of moments, this split acts on a three-step random-walk sum that is exactly zero with positive probability. The gain is first order in the size of the split, whereas the loss from reducing the variance carried by the rare large service time is only second order. A sufficiently small split therefore improves the mean waiting time. The conjectured benchmark is available in closed form and the improvement is certified analytically; the numerical calculations later in the paper only quantify and independently check the effect.

The main difficulty is that the same unknown distribution is used repeatedly. In a one-period moment problem, the objective is linear in the unknown probability law. In a queue, that law affects every finite-horizon sum of the underlying random walk, so the optimization is nonlinear and generally nonconvex. From a distributionally robust viewpoint, this is a particularly difficult moment problem: exact moment classes on unbounded support need not be weakly closed, while repeated i.i.d.~sampling destroys the linear structure of the usual generalized moment problem \citep{WiesemannKuhnSim2014,KuhnShafieeWiesemann2025,vanEekelenLeeuwaarden2022}. It also helps explain why replacing variance by mean absolute deviation leads to a much more tractable extremal queue \citep{vanEekelenHertogLeeuwaarden2022}.

Our contribution has three parts. First, we give a self-contained proof of Daley's limiting formula, taking care to separate weak convergence from convergence of mean waiting times. Second, we construct an explicit three-point service distribution and prove that its limiting mean waiting time is strictly larger than the conjectured value. Third, we check the construction for large yet finite service time using two independent numerical methods. In fact, a three-point distribution with finite support already exceeds the conjectured limiting value. The improvement is small, which helps explain why the two-point candidate remained numerically convincing for so long.

The next section gives the model and states the conjectured bound. Section 3 explains how the counterexample is constructed and proves the main result. Section 4 checks the construction numerically for finite large service time. Section 5 discusses what the result changes and what remains open.

\section{Problem and conjectured bound}

Let $U$ and $V$ denote generic interarrival and service times in a stable GI/GI/1 queue, with laws $F$ and $G$. Let $W(F,G)$ denote the stationary waiting time. Following \citet{ChenWhittAlgorithms}, we use random variables and their laws interchangeably in the arguments of $W(\cdot,\cdot)$. Let $D_c$ denote the degenerate law concentrated at $c$. We normalize $\E U=1$ and write $\E V=\rho\in(0,1)$. For fixed $c_a^2$ and $\sigma_s^2$, define
\[
\mathcal F_2=\{F: U\ge0,\ \E U=1,\ \Var(U)=c_a^2\},\qquad
\mathcal G_2=\{G: V\ge0,\ \E V=\rho,\ \Var(V)=\sigma_s^2\},
\]
and $\mathcal Q_2=\mathcal F_2\times\mathcal G_2$. Write $c_s^2=\sigma_s^2/\rho^2$. The extremal problem is
\(\sup_{(F,G)\in\mathcal Q_2}\E W(F,G).\)

For independent i.i.d.~sequences $\{U_i\}$ and $\{V_i\}$, let
\(
S_n=\sum_{i=1}^n(V_i-U_i)
\).
The stationary waiting time satisfies Spitzer's identity
\[
\E W=\sum_{n\ge1}\frac1n\E[S_n^+].
\tag{1}\label{eq:spitzer}
\]
Throughout, $x^+=\max\{x,0\}$ and $X_n\Rightarrow X$ denotes weak convergence.

The two conjectures are stated explicitly in Section 10.10 of \citet{DaleyKreininTrengove1992}. Their Conjecture I, denoted $(\mathrm{DKT\text{-}I})$, asserts
\[
\sup_{F\in\mathcal F_2,\,G\in\mathcal G_2}\E W(F,G)
=
\sup_{F\in\mathcal F_2}\E W(F,D_\rho)
+
\frac{\sigma_s^2}{2(1-\rho)}.
\tag{DKT-I}
\]
Their Conjecture II, $(\mathrm{DKT\text{-}II})$, identifies the deterministic-service extremizer as the quasi-Bernoulli law $F_0$:
\[
\sup_{F\in\mathcal F_2}\E W(F,D_\rho)=\E W(F_0,D_\rho).
\tag{DKT-II}
\]
After the normalization $\E U=1$, $F_0$ is supported on $\{0,1+c_a^2\}$ with probabilities $c_a^2/(1+c_a^2)$ and $1/(1+c_a^2)$.

For an upper service point $H>\rho$ with $H\ge\rho+\sigma_s^2/\rho$, define the two-point law $G_{u,H}$ by
\[
V_H=
\begin{cases}
\displaystyle \rho-\frac{\sigma_s^2}{H-\rho},
&\text{with probability }\displaystyle \frac{(H-\rho)^2}{(H-\rho)^2+\sigma_s^2},\\[3mm]
H,
&\text{with probability }\displaystyle \frac{\sigma_s^2}{(H-\rho)^2+\sigma_s^2}.
\end{cases}
\tag{2}\label{eq:Gu}
\]
A direct calculation gives $\E V_H=\rho$ and $\Var(V_H)=\sigma_s^2$ for every admissible $H$, whereas $V_H\Rightarrow\rho$ as $H\to\infty$. Thus the weak limit loses the prescribed service variance.

Taken together, DKT-I and DKT-II point to the pair consisting of $F_0$ arrivals and the service sequence $G_{u,H}$. Daley's formula gives the limiting mean waiting time for this particular service sequence. DKT-I goes further and conjectures that no other service distribution with the same first two moments can give a larger service-side contribution. DKT-II identifies the proposed worst-case arrival distribution when service is deterministic. Chen and Whitt subsequently formulated and studied this two-point candidate in detail \citep{ChenWhittAlgorithms,ChenWhittNumerical,ChenWhittThreeTwo}. We return in Section~\ref{sec:discussion} to earlier results in which one of the two proposed distributions is not optimal, the later correction, and the valid higher-cumulant results.

The service sequence \eqref{eq:Gu} is the one used to motivate DKT-I. Equation (10.2) of \citet{DaleyKreininTrengove1992}, attributed there to weak-convergence methods from an unpublished manuscript of Daley, gives its limiting mean waiting time exactly. In our normalization,
\[
\lim_{H\to\infty}\E W(U,G_{u,H})
=
\E W(U,D_\rho)
+
\frac{\sigma_s^2}{2(1-\rho)}.
\tag{3}\label{eq:daley}
\]
\rev{Daley's formula gives a simple additive effect of the rare large service time.} Sending the service variance to an increasingly large value contributes exactly $\sigma_s^2/[2(1-\rho)]$ on top of the deterministic-service queue. This is the basis of $(\mathrm{DKT\text{-}I})$, which conjectures that no other service-time distribution with the same first two moments can produce a larger service-side contribution. \rev{Daley's formula correctly evaluates the two-point rare-service sequence. Our counterexample shows, however, that this sequence is not globally extremal under the same moment constraints.} Because weak convergence alone does \emph{not} justify convergence of mean waiting times, we give a complete proof for the bounded-arrival setting needed below.

\begin{proposition}[Daley's limiting formula]
\label{prop:daley}
Assume that $U$ is bounded and nonnegative, with $\E U=1$, and let $V_H$ have the law \eqref{eq:Gu}. Let $W_H$ be the stationary waiting time for service law $V_H$, and let $W_D$ be the stationary waiting time for deterministic service $D_\rho$. Then
\[
W_H\Rightarrow W_D
\quad\text{and}\quad
\lim_{H\to\infty}\E W_H
=
\E W_D+\frac{\sigma_s^2}{2(1-\rho)}.
\]
\end{proposition}

\begin{proof}
First, $V_H\Rightarrow \rho$ and $\E V_H=\rho$ for every admissible $H$. Since the $V_H$ are nonnegative, weak convergence together with convergence of the first moments implies uniform integrability of $\{V_H\}$. The increments $X_H=V_H-U$ therefore converge weakly to $X_D=\rho-U$, have the common negative mean $\E X_H=-(1-\rho)$, and satisfy $X_H^+\le V_H$. \rev{We can now apply the standard continuity theorem for the stationary Lindley recursion, for example \citet[Corollary X.6.4]{Asmussen2003}:} weak convergence of the increments, their common negative drift, and uniform integrability of the positive parts imply convergence of the stationary random-walk maxima. Hence
\[
W_H\Rightarrow W_D.
\tag{4}\label{eq:WHweak}
\]
The continuity theorem gives only $W_H\Rightarrow W_D$. It does not imply, and we will not use, $\E W_H\to\E W_D$. Indeed, convergence of the means is false for the sequence considered here.

Second, introduce the unused-capacity variable
\(I_H=(U-W_H-V_H)^+.\)
For each fixed $H$, the increment $V_H-U$ has bounded support and negative mean. Its stationary random-walk maximum therefore has a finite second moment, which is all that is needed to square Lindley's recursion. Writing
\(W_H'=(W_H+V_H-U)^+\)
for the next stationary waiting time, we have
\(W_H+V_H-U=W_H'-I_H, \ W_H'I_H=0.\)
Hence
\((W_H+V_H-U)^2=(W_H')^2+I_H^2.\)
Taking expectations, using stationarity and independence of $W_H$ from the next pair $(U,V_H)$, and cancelling $\E W_H^2$ gives the exact identity
\[
2(1-\rho)\E W_H
=
\E(V_H-U)^2-\E I_H^2
=
\Var(U)+\sigma_s^2+(1-\rho)^2-\E I_H^2.
\tag{5}\label{eq:balanceH}
\]
This is the classical idle-time identity behind Kingman's bound; see \citet{Marshall1968,RaoFeldman2001} and \citet[Section X.2]{Asmussen2003}.

Now use \eqref{eq:WHweak}. The stationary workload is independent of the next interarrival and service times, so
\((W_H,U,V_H)\Rightarrow(W_D,U,\rho).\)
The map $(w,u,v)\mapsto(u-w-v)^+$ is continuous, and therefore
\(I_H\Rightarrow I_D:=(U-W_D-\rho)^+.\)
\rev{The unused-capacity variable is much easier to control than the waiting time: for every $H$,}
\(0\le I_H\le U.\)
Because $U$ is bounded, $I_H^2$ is uniformly bounded, and consequently
\[
\E I_H^2\longrightarrow\E I_D^2.
\tag{6}\label{eq:Iconv}
\]
Taking limits in the exact identity \eqref{eq:balanceH} therefore yields
\[
2(1-\rho)\lim_{H\to\infty}\E W_H
=
\Var(U)+\sigma_s^2+(1-\rho)^2-\E I_D^2.
\tag{7}\label{eq:limitbalance}
\]
For the deterministic-service queue, the same identity gives
\[
2(1-\rho)\E W_D
=
\Var(U)+(1-\rho)^2-\E I_D^2.
\tag{8}\label{eq:balanceD}
\]
Subtracting \eqref{eq:balanceD} from \eqref{eq:limitbalance} proves
\(
\lim_{H\to\infty}\E W_H-\E W_D
=
\frac{\sigma_s^2}{2(1-\rho)}
\).
\end{proof}

There is also a simple rare-event explanation for \eqref{eq:daley}. The large service value is of order $H$ and occurs with probability of order $\sigma_s^2/H^2$. Such a job creates a workload of order $H$. Since the mean drift is $-(1-\rho)$ per customer, it takes order $H/(1-\rho)$ customers for this workload to disappear. The resulting area under the workload path is therefore of order $H^2/[2(1-\rho)]$. Multiplying by a probability of order $\sigma_s^2/H^2$ leaves the constant $\sigma_s^2/[2(1-\rho)]$. The idle-time proof above makes this argument exact without having to analyze the exceptional busy period directly.

Combining \eqref{eq:daley} with $(\mathrm{DKT\text{-}II})$ produces the familiar joint candidate
\[
\sup_{(F,G)\in\mathcal Q_2}\E W(F,G)
\stackrel{?}{=}
\lim_{H\to\infty}\E W(F_0,G_{u,H}).
\tag{9}\label{eq:CW}
\]
The counterexample below shows that the joint equality in \eqref{eq:CW} is false. It does not determine which of DKT-I and DKT-II fails separately.

\section{A three-point counterexample}

\rev{\subsection{Two uses of the variance budget}}

\rev{Can a small part of the variance be used more effectively near the usual service value? If $d^2$ units of variance are moved away from the rare large value, its limiting contribution falls only by order $d^2$. It is therefore enough to find a change near the usual service value that produces a first-order gain.}

\rev{\subsection{How to create a first-order local gain}}

\rev{Spitzer's formula shows where such a gain can come from. Every term contains $x^+$, which is linear except for its kink at zero. Suppose the unperturbed random walk has positive probability of being exactly zero after some number of steps. A centered perturbation of size $d$ then creates a positive contribution of order $d$ on that event. By contrast, a symmetric split of size $d$ uses only $d^2$ units of variance. The same simple observation appears in classical moment bounds for positive-part losses \citep{Scarf1958,GallegoMoon1993,Lo1987,BertsimasPopescu2005,Popescu2005}.}

\rev{We choose the moments so that, with deterministic service at the conjectured value, the random walk is exactly zero after a small number of steps with positive probability. Specifically, let}
\(\rho=c_a^2=c_s^2=\frac12.\)
\rev{Then}
\[
U_0=
\begin{cases}
0,&\text{with probability }1/3,\\
3/2,&\text{with probability }2/3.
\end{cases}
\qquad
\sigma_s^2=\frac18.
\]
For the two-point candidate, the usual service value converges to $1/2$, while the rare large value carries the entire variance $1/8$.

With deterministic service $1/2$, a one-step increment is $1/2$ when $U_0=0$ and $-1$ when $U_0=3/2$. After three steps the sum is exactly zero whenever exactly one of the three interarrival times equals $3/2$, an event of probability $2/9$. A small symmetric change in the service time therefore acts exactly at the kink of $x^+$.

\rev{\subsection{The three-point construction}}
\rev{We keep the rare large service value, but split the usual service value into two nearby values. The split creates the gain at zero, while the rare large value carries the remaining variance.}

Let
\(B_d=\frac12+d\varepsilon, \ \Pp(\varepsilon=1)=\Pp(\varepsilon=-1)=\frac12.\)
The distribution $B_d$ has mean $1/2$ and variance $d^2$. To keep the prescribed service variance exactly, put $L_H=H-1/2$ and choose $p_H\in(0,1)$ so that
\[
(1-p_H)d^2+\frac{p_H}{1-p_H}L_H^2=\frac18.
\tag{10}\label{eq:pH}
\]
Set $c_H=p_HL_H/(1-p_H)$, suppressing the dependence of $p_H$ and $c_H$ on $d$, and define
\[
V_{H,d}=
\begin{cases}
1/2-c_H-d,&\text{with probability }(1-p_H)/2,\\
1/2-c_H+d,&\text{with probability }(1-p_H)/2,\\
H,&\text{with probability }p_H.
\end{cases}
\tag{11}\label{eq:VHd}
\]
The correction $c_H$ keeps the mean fixed, while \eqref{eq:pH} divides the variance between the two nearby service values and the rare large value.

\begin{lemma}[Exact feasibility]
\label{lem:moment}
For every fixed $d$ with $0<d<1/2$ and $d^2<1/8$, the law $V_{H,d}$ is nonnegative for all sufficiently large $H$, has mean $1/2$ and variance $1/8$ exactly, and satisfies
\(p_HL_H^2\to\frac18-d^2, \ p_H=O(H^{-2}), \ c_H=O(H^{-1}).\)
\end{lemma}

\begin{proof}
By construction,
\[
\E V_{H,d}
=(1-p_H)\left(\frac12-c_H\right)+p_HH
=\frac12-(1-p_H)c_H+p_HL_H
=\frac12,
\]
where the last equality uses $c_H=p_HL_H/(1-p_H)$.

Because the two ordinary support points are symmetric around $1/2-c_H$, their conditional variance is $d^2$. Using the already established mean $1/2$, the total variance is therefore
\begin{align*}
\Var(V_{H,d})
&=(1-p_H)\bigl(d^2+c_H^2\bigr)+p_HL_H^2\\
&=(1-p_H)d^2+\frac{p_H^2}{1-p_H}L_H^2+p_HL_H^2\\
&=(1-p_H)d^2+\frac{p_H}{1-p_H}L_H^2.
\end{align*}
Thus \eqref{eq:pH} is exactly the condition $\Var(V_{H,d})=1/8$.

For fixed $H$, define
\(f_H(p)=(1-p)d^2+\frac{p}{1-p}L_H^2, \ 0\le p<1.\)
Then $f_H(0)=d^2<1/8$, $f_H(p)\to\infty$ as $p\uparrow1$, and
\(f_H'(p)=-d^2+\frac{L_H^2}{(1-p)^2}>0\)
for all sufficiently large $H$. Hence there is a unique solution $p_H\in(0,1)$ of \eqref{eq:pH}.

It remains to identify its scale. Equation \eqref{eq:pH} can be rewritten as
\[
\frac{p_HL_H^2}{1-p_H}=\frac18-(1-p_H)d^2.
\tag{12}\label{eq:pHasym}
\]
The right-hand side is bounded, whereas $L_H\to\infty$; therefore $p_H\to0$. Returning to \eqref{eq:pHasym} then gives
\(p_HL_H^2\longrightarrow \frac18-d^2.\)
Consequently $p_H=O(L_H^{-2})=O(H^{-2})$, and
\(c_H=\frac{p_HL_H}{1-p_H}=O(H^{-1}).\)
Finally, $c_H\to0$ and $d<1/2$, so the lower ordinary support point $1/2-c_H-d$ is nonnegative for all sufficiently large $H$.
\end{proof}

The same argument works when the limiting service distribution is not deterministic. Suppose the finite service distributions converge to a bounded random variable $B$. The variance that remains in $B$ affects the limiting queue directly, while the remaining variance carried by rare large service times contributes through the same additive term as before. This gives the following extension.

\begin{proposition}[Variance retained in the limiting service distribution]
\label{prop:decomp}
Let $U$ and $B$ be bounded and nonnegative with $\E U=1$, $\E B=\rho<1$, and $\Var(B)=\tau^2$. Suppose \rev{each $V_H$ is bounded and nonnegative}, $V_H\Rightarrow B$, $\E V_H=\rho$, and $\Var(V_H)=\sigma^2$ for every $H$. Then $\tau^2\le\sigma^2$ and
\[
\lim_{H\to\infty}\E W(U,V_H)
=
\E W(U,B)+\frac{\sigma^2-\tau^2}{2(1-\rho)}.
\tag{13}\label{eq:decomp}
\]
\end{proposition}

\begin{proof}
Write $W_H$ and $W_B$ for the stationary waiting times corresponding to service laws $V_H$ and $B$.

Because $V_H\Rightarrow B$ and $\E V_H=\E B=\rho$, with all variables nonnegative, the family $\{V_H\}$ is uniformly integrable. Also, by lower semicontinuity of the second moment,
\(\E B^2\le\liminf_{H\to\infty}\E V_H^2=\rho^2+\sigma^2,\)
so $\tau^2\le\sigma^2$. Hence the increment laws $V_H-U$ converge weakly to $B-U$, their means are all equal to $-(1-\rho)$, and their positive parts are uniformly integrable because $(V_H-U)^+\le V_H$. The same continuity theorem used in Proposition~\ref{prop:daley} therefore yields
\[
W_H\Rightarrow W_B.
\tag{14}\label{eq:coreweak}
\]
Again, this is only a distributional statement; no convergence of the means $\E W_H$ is being inferred from it.

Define the unused-capacity variables
\(I_H=(U-W_H-V_H)^+, \ I_B=(U-W_B-B)^+.\)
Since the stationary workload is independent of the next interarrival and service times, \eqref{eq:coreweak}, $V_H\Rightarrow B$, and the continuous-mapping theorem imply
\(I_H\Rightarrow I_B.\)
Moreover $0\le I_H\le U$ for every $H$. Because $U$ is bounded, the family $\{I_H^2\}$ is uniformly integrable, and therefore
\[
\E I_H^2\longrightarrow \E I_B^2.
\tag{15}\label{eq:coreIconv}
\]

\rev{Because $U$ and each $V_H$ are bounded and the drift is strictly negative, the corresponding stationary workloads have finite second moments; the same is true for the queue with service distribution $B$. Hence the squared Lindley recursion used above is integrable and the idle-time identity applies to both queues.}
For each finite $H$, the idle-time identity gives
\[
2(1-\rho)\E W_H
=
\Var(U)+\sigma^2+(1-\rho)^2-\E I_H^2.
\tag{16}\label{eq:corebalanceH}
\]
The same identity for the limiting core queue is
\[
2(1-\rho)\E W_B
=
\Var(U)+\tau^2+(1-\rho)^2-\E I_B^2.
\tag{17}\label{eq:corebalanceB}
\]
Taking the limit in \eqref{eq:corebalanceH} is legitimate because the only $H$-dependent term on the right-hand side is $\E I_H^2$, whose convergence was established in \eqref{eq:coreIconv}. Thus
\[
2(1-\rho)\lim_{H\to\infty}\E W_H
=
\Var(U)+\sigma^2+(1-\rho)^2-\E I_B^2.
\]
Subtracting \eqref{eq:corebalanceB} gives
\[
2(1-\rho)\left(\lim_{H\to\infty}\E W_H-\E W_B\right)
=\sigma^2-\tau^2,
\]
which is exactly \eqref{eq:decomp}.
\end{proof}

For \eqref{eq:VHd}, the limiting service distribution is $B_d$, so $\tau^2=d^2$ and $2(1-\rho)=1$. Hence
\[
\lim_{H\to\infty}\E W(U_0,V_{H,d})
=
\E W(U_0,B_d)+\frac18-d^2.
\tag{18}\label{eq:ours}
\]
Every admissible finite-$H$ distribution in this sequence has variance $1/8$ exactly; only the limiting distribution has the smaller variance $d^2$. Thus weak convergence loses part of the second moment, exactly as in the moment problems discussed in the introduction.

The following lemma quantifies the gain from the two nearby service values.

\begin{lemma}[Linear local gain]
\label{lem:gain}
For $0<d\le1/2$,
\[
\E W(U_0,B_d)-\E W(U_0,D_{1/2})\ge\frac d{18}.
\]
\end{lemma}

\begin{proof}
Let
\[
S_n^{(0)}=\sum_{i=1}^n\left(\frac12-U_i\right),
\qquad
S_n^{(d)}=\sum_{i=1}^n(B_{d,i}-U_i),
\]
where the $U_i$ are i.i.d.~with law $F_0$, $B_{d,i}=1/2+d\varepsilon_i$, and the $\varepsilon_i$ are i.i.d.~and independent of the arrival sequence, satisfying
\(\mathbb{P}(\varepsilon_i=1) = \mathbb{P}(\varepsilon_i=-1) = \frac12.\)
Thus
\(
B_{d,i}=\frac12+d\varepsilon_i
\)
takes the values $1/2-d$ and $1/2+d$, each with probability $1/2$.

Then
\(S_n^{(d)}=S_n^{(0)}+dR_n, \ R_n=\sum_{i=1}^n\varepsilon_i, \ \E R_n=0.\)
Condition on $U_1,\ldots,U_n$, or equivalently on $S_n^{(0)}$. Since $x\mapsto x^+$ is convex,
\begin{align*}
\E\!\left[(S_n^{(d)})^+\mid U_1,\ldots,U_n\right]
&=\E\!\left[(S_n^{(0)}+dR_n)^+\mid U_1,\ldots,U_n\right]\\
&\ge \left(S_n^{(0)}+d\E R_n\right)^+
=(S_n^{(0)})^+.
\end{align*}
Taking expectations shows that every term in the difference of the two Spitzer series is nonnegative:
\[
\E W(U_0,B_d)-\E W(U_0,D_{1/2})
=
\sum_{n\ge1}\frac1n
\left\{
\E[(S_n^{(d)})^+]-\E[(S_n^{(0)})^+]
\right\}.
\tag{19}\label{eq:spitzerdiff}
\]

Since every summand in \eqref{eq:spitzerdiff} is nonnegative, any single term yields a valid lower bound on the total gain. We choose $n=3$ because it is the first horizon at which the unperturbed partial sum can equal zero with positive probability. \rev{At this point the kink of $x\mapsto x^+$ turns the mean-zero perturbation into a first-order gain in $d$.}
We now retain only the term $n=3$. Let $K_3$ denote the number of the first three interarrival times that equal $3/2$. Since $\Pp(U_i=3/2)=2/3$,
\(K_3\sim\operatorname{Bin}(3,2/3), \ S_3^{(0)}=\frac32-\frac32K_3.\)
\rev{Thus $S_3^{(0)}=0$ exactly when $K_3=1$, which occurs with probability}
\(\Pp(K_3=1) =\binom31\left(\frac23\right)\left(\frac13\right)^2 =\frac29.\)
On this event,
\((S_3^{(d)})^+-(S_3^{(0)})^+ =(dR_3)^+.\)
Now $R_3=\varepsilon_1+\varepsilon_2+\varepsilon_3$ takes the values $3,1,-1,-3$ with probabilities $1/8,3/8,3/8,1/8$, so
\(\E R_3^+=3\cdot\frac18+1\cdot\frac38=\frac34.\)
Consequently the increase in the $n=3$ expectation is at least
\(\frac29\,d\,\frac34=\frac d6.\)
Spitzer's coefficient at $n=3$ is $1/3$. Using nonnegativity of all the remaining terms in \eqref{eq:spitzerdiff},
\(\E W(U_0,B_d)-\E W(U_0,D_{1/2}) \ge \frac13\cdot\frac d6 =\frac d{18}.\)
\end{proof}

\begin{theorem}[Counterexample]
\label{thm:main}
For $\rho=c_a^2=c_s^2=1/2$ and every $0<d<1/18$,
\[
\lim_{H\to\infty}
\left\{
\E W(U_0,V_{H,d})-\E W(U_0,G_{u,H})
\right\}
\ge
\frac d{18}-d^2>0.
\tag{20}\label{eq:gap}
\]
Consequently, the asymptotic two-point bound obtained by combining $(\mathrm{DKT\text{-}I})$ and $(\mathrm{DKT\text{-}II})$, equivalently Conjecture~1(b) of \citet[Section~7.2]{ChenWhittCumulants}, is false.
\end{theorem}

\begin{proof}
The two service sequences have the same prescribed mean and variance for all sufficiently large $H$, but they converge to different service distributions. For the two-point sequence $G_{u,H}$, Proposition~\ref{prop:daley} gives
\[
\lim_{H\to\infty}\E W(U_0,G_{u,H})
=
\E W(U_0,D_{1/2})+\frac18.
\tag{21}\label{eq:oldlimit}
\]
For the three-point sequence $V_{H,d}$, the limiting service distribution is $B_d$, whose variance is $d^2$. Proposition~\ref{prop:decomp} therefore gives
\[
\lim_{H\to\infty}\E W(U_0,V_{H,d})
=
\E W(U_0,B_d)+\frac18-d^2.
\tag{22}\label{eq:newlimit}
\]
\rev{Subtracting \eqref{eq:oldlimit} from \eqref{eq:newlimit} shows the tradeoff directly:}
\[
\lim_{H\to\infty}
\left\{
\E W(U_0,V_{H,d})-\E W(U_0,G_{u,H})
\right\}
=
\underbrace{\E W(U_0,B_d)-\E W(U_0,D_{1/2})}_{\text{gain from the two nearby service values}}
-d^2.
\tag{23}\label{eq:tradeoff}
\]
Lemma~\ref{lem:gain} bounds the first term below by $d/18$. Hence
\[
\lim_{H\to\infty}
\left\{
\E W(U_0,V_{H,d})-\E W(U_0,G_{u,H})
\right\}
\ge \frac d{18}-d^2.
\]
This quantity is strictly positive whenever $0<d<1/18$, proving \eqref{eq:gap}. Since both finite-$H$ sequences satisfy the same moment constraints, this strict limiting improvement contradicts the joint bound conjectured by combining $(\mathrm{DKT\text{-}I})$ and $(\mathrm{DKT\text{-}II})$.
\end{proof}

The theorem shows that $(\mathrm{DKT\text{-}I})$ and $(\mathrm{DKT\text{-}II})$ cannot both hold, but it does not identify which conjecture fails separately: $(\mathrm{DKT\text{-}I})$ contains the full deterministic-service supremum, while $(\mathrm{DKT\text{-}II})$ identifies that supremum with the $F_0/D/1$ queue.

For an explicit lower bound, choose $d=1/36$. Then Theorem~\ref{thm:main} guarantees a limiting improvement of at least
\(\frac{d}{18}-d^2=\frac1{1296}=0.0007716049\ldots.\)
This number is a lower bound, not the exact gap: the proof keeps only the $n=3$ term of Spitzer's series and discards the nonnegative gains from all other horizons. The conjectured value can also be evaluated explicitly. Under deterministic service $1/2$, scaling the Lindley increments by two gives the integer-valued random walk
\[
X=
\begin{cases}
1,&1/3,\\
-2,&2/3.
\end{cases}
\]
Let $X_i$ be i.i.d.~copies of $X$ and $M=\sup_{n\ge0}\sum_{i=1}^nX_i$. The walk is upward skip-free, so reaching level $k$ means hitting it exactly. If $r>1$ solves $\E r^X=1$, then $r^{\sum_{i=1}^nX_i}$ is a martingale. Here
\(\frac13r+\frac23r^{-2}=1, \ r^3-3r^2+2=0,\)
and the root greater than one is $r=1+\sqrt3$. To justify the passage probability, let $Z_n=\sum_{i=1}^nX_i$ and, for $m\ge1$, stop the martingale $r^{Z_n}$ at
\(\tau_{k,m}=\inf\{n\ge0: Z_n=k\text{ or }Z_n\le -m\}.\)
The upward step is $+1$, so the upper boundary is hit without overshoot; the downward step is $-2$, so the lower overshoot is uniformly bounded. Optional stopping therefore gives
\[
1=r^k\Pp(Z_{\tau_{k,m}}=k)
+\E\!\left[r^{Z_{\tau_{k,m}}}; Z_{\tau_{k,m}}\le-m\right].
\]
The second term is at most $r^{-m+1}$ and vanishes as $m\to\infty$. Since the random walk has negative drift, letting $m\to\infty$ yields, with $\tau_k=\inf\{n\ge0:Z_n=k\}$,
\(\Pp(M\ge k)=\Pp(\tau_k<\infty)=r^{-k}, \ k\ge1.\)
Therefore
\(\E M=\sum_{k\ge1}\Pp(M\ge k) =\frac{1}{r-1} =\frac1{\sqrt3}.\)
The increments $X$ are twice the original Lindley increments, so the corresponding all-time maximum is also twice the original workload. Hence $W\overset{d}{=}M/2$, and
\[
\E W(U_0,D_{1/2})=\frac{\sqrt3}{6},
\qquad
\lim_{H\to\infty}\E W(U_0,G_{u,H})
=
\frac{\sqrt3}{6}+\frac18
=0.4136751346\ldots.
\]
\section{Numerical check for finite \texorpdfstring{$H$}{H}}
\label{sec:numerics}

\rev{The theorem is asymptotic, but the comparison can also be made directly for finite $H$. For each admissible $H$, both service distributions satisfy the moment constraints exactly. We use two independent calculations.}

We fix $d=1/36$ and compare $G_{u,H}$ from \eqref{eq:Gu} with $V_{H,d}$ from \eqref{eq:VHd}.

\paragraph{Spitzer series.}
The starting point is the exact identity
\(\E W=\sum_{n\ge1}\frac1n\E[S_n^+],\)
already used in \eqref{eq:spitzer}. \rev{For each fixed $n$, $\E[S_n^+]$ can be evaluated by conditioning on a small number of binomial counts. The resulting finite sums are exact. Appendix~\ref{app:numerics} derives them and gives the two error bounds used in the computation: one for omitted occurrences of the large service value and one for the tail $n>N$ of Spitzer's series. The truncation errors are thus controlled analytically; the reported values use floating-point arithmetic.}

\paragraph{Pollaczek integral.}
\rev{We also compute the mean from the Pollaczek contour representation \citep{AbateChoudhuryWhitt1993,BoonJanssenLeeuwaarden2023}. Let}
\(\phi(s)=\E e^{s(V-U_0)},\)
\rev{and let $\eta>0$ solve $\phi(\eta)=1$. With $z=-\eta/2+iy$,}
\[
\E W
=-\frac1\pi\int_0^\infty
\operatorname{Re}\left\{
\frac{\log(1-\phi(-z))}{z^2}
\right\}\,dy.
\tag{24}\label{eq:pollaczek}
\]
\rev{Appendix~\ref{app:numerics} describes the continuous logarithm and the mesh used to evaluate this integral. The Pollaczek quadrature has no rigorous error bound; we use it as an independent check.}

\rev{Appendix~\ref{app:numerics} reports the numerical results together with the corresponding second and third waiting-time cumulants.}

\rev{The two calculations agree closely.} At $H=10$ the particular choice $d=1/36$ is still worse than the corresponding two-point distribution. At $H=30$ the three-point distribution gives a larger value than the two-point distribution with the same $H$, although its value $0.4130873\ldots$ is still below the conjectured limiting value $0.4136751\ldots$. At $H=100$, the three-point mean is approximately $0.4144434$. The exact rational certificate in Appendix~\ref{app:numerics} establishes
\[
\E W(U_0,V_{100,1/36})\ge0.414027995765
>0.413676>\lim_{H\to\infty}\E W(U_0,G_{u,H}),
\]
and $\E W(U_0,G_{u,100})<0.41333$. Thus both steady-state bounds in Conjecture~1(a,b) of \citet[Section~7.2]{ChenWhittCumulants} fail, independently of floating-point arithmetic. At $H=1000$, Spitzer and Pollaczek give finite-$H$ gaps $0.0013183$ and $0.0013179$, respectively.

\rev{The limiting value follows from the analytic formula together with a numerical evaluation for the two-point distribution $B_{1/36}$.} The full Spitzer series gives
\(\E W(U_0,B_{1/36})\approx0.290785513277,\)
with a Chernoff remainder below $10^{-103}$ after $1000$ terms. Hence
\[
\lim_{H\to\infty}\E W(U_0,V_{H,1/36})
\approx0.290785513277+\frac18-\frac1{1296}
\approx0.415013908338,
\]
and therefore the actual limiting gap for this fixed $d$ is
\[
\lim_{H\to\infty}\left\{\E W(U_0,V_{H,1/36})-\E W(U_0,G_{u,H})\right\}
\approx0.001338773744.
\tag{25}\label{eq:actualgap}
\]
\rev{This exceeds the analytical lower bound} $1/1296=0.000771604938\ldots$ because the proof of Lemma~\ref{lem:gain} keeps only the $n=3$ Spitzer contribution. The other horizons add further positive gains.

\begin{figure}[t]
\centering
\includegraphics[width=0.62\textwidth]{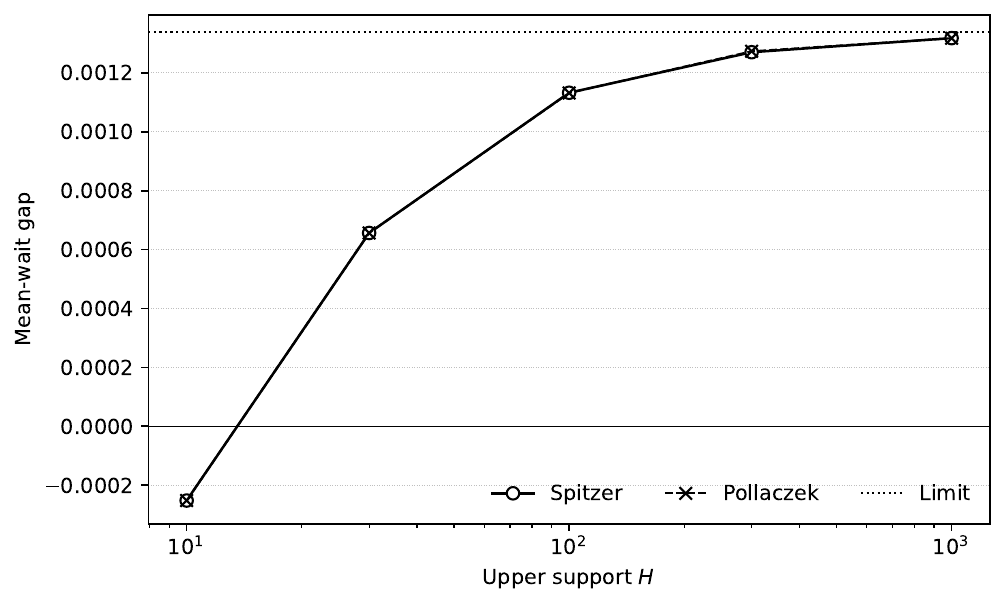}
\caption{Finite-support mean-waiting gap for $d=1/36$, defined as three-point minus two-point. The gap is negative at $H=10$, becomes positive between $H=10$ and $H=30$, and then approaches the positive limiting gap in \eqref{eq:actualgap}. Open circles mark the Spitzer calculation and crosses the independent Pollaczek calculation; the two are nearly indistinguishable.}
\label{fig:gapH}
\end{figure}

The improvement is small: the limiting gain is about $0.32\%$ of the conjectured value. It is also difficult to detect numerically, as the probability of the large service time decreases like $H^{-2}$, while the two smaller service values differ by only $2d=1/18$. Chen and Whitt searched broadly over bounded-support two- and three-point families and repeatedly found evidence for the two-point candidate \citep{ChenWhittNumerical,ChenWhittThreeTwo}.

\section{Discussion}
\label{sec:discussion}

\noindent\textbf{What the counterexample changes.}
The counterexample does not invalidate the rare-service mechanism. Rare large service times remain important: a value of order $H$ with probability of order $H^{-2}$ carries an order-one amount of variance and makes an order-one contribution to the mean waiting time. What fails is the claim that \emph{all} service variance should be allocated to that mechanism. Proposition~\ref{prop:decomp} makes the tradeoff explicit. If the service variables $V_H$ converge weakly to a bounded random variable $B$ with mean $\rho$, while rare large values carry the remaining variance, then
\[
\lim_{H\to\infty}\E W(U,V_H)
=
\E W(U,B)+\frac{\sigma_s^2-\Var(B)}{2(1-\rho)}.
\tag{26}\label{eq:reduced}
\]
For a fixed bounded arrival distribution, the problem within this bounded-core construction is
\[
\sup_B\left\{\E W(U,B)-\frac{\Var(B)}{2(1-\rho)}\right\},
\qquad B\ge0\text{ bounded},\quad \E B=\rho,\quad \Var(B)\le\sigma_s^2.
\tag{27}\label{eq:coreproblem}
\]
Every such core is attainable: mix a scaled core $a_H B$ with $H$ of probability $p_H$, where $a_H=(\rho-p_H H)/[(1-p_H)\rho]$. As $p_H$ ranges from $0$ to $\rho/H$, the variance varies continuously from $\Var(B)$ to $\rho(H-\rho)$. Thus for large $H$ it attains $\sigma_s^2$; the variance identity gives $p_H=O(H^{-2})$ and $a_H\to1$. The two-point candidate puts no variance among the usual service times, so that $B\equiv\rho$. Our theorem shows that retaining some variability among these usual service times can increase the mean waiting time. In our example, two nearby service values create this local variability while a third, increasingly large value carries the remaining variance.

Under exact mean--variance information on an unbounded support, a vanishing amount of probability can move farther and farther into the tail while preserving the second moment. Such ambiguity sets need not be weakly closed; this issue and its consequences for DRO are discussed explicitly by \citet[Example~3.9]{KuhnShafieeWiesemann2025}, building on the broader moment-based DRO literature \citep{WiesemannKuhnSim2014,BertsimasPopescu2005,DelageYe2010}. The queue adds a second difficulty: the same law is sampled repeatedly, so the objective is not a linear functional of that law. Our construction exploits both effects: the rare large service time carries variance that is lost in the weak limit, while the two nearby service values exploit the kink of the positive-part function.

\medskip
\noindent\textbf{Why the mean is special.}
Chen and Whitt had already identified the feature that turns out to be crucial here. Their numerical work searched both two- and three-point families and gave substantial support to the two-point candidate \citep{ChenWhittAlgorithms,ChenWhittNumerical,ChenWhittThreeTwo}. Their Tchebycheff-system program then appeared to provide an analytical explanation. The subsequent correction showed that the mean argument required more regularity than had been established, whereas their later cumulant paper obtained valid endpoint results for cumulants of order at least two under bounded-support conditions \citep{ChenWhitt2021,ChenWhittErrata,ChenWhittCumulants}. Their cumulant paper makes the distinction particularly clear: the higher positive-part powers have the smooth sign structure needed by the Tchebycheff argument, whereas $x^+$ does not.

The mean waiting time is built from terms $\E[S_n^+]$. At a point where $S_n=0$ with positive probability, a centered perturbation of size $d$ produces an order-$d$ increase because $x^+$ has a kink at zero. Yet the same perturbation consumes only order $d^2$ of the variance budget. This is consistent with the Chen--Whitt higher-cumulant results and with the finite-$H$ calculations in Appendix~\ref{app:numerics}.

\medskip
\noindent\textbf{What may still be true.}
The result rules out the joint two-point candidate, but much of its structure may survive. A plausible next conjecture is that the service-side extremal sequence still consists of a rare large service value together with a bounded core having at most two support points. This would give a two-point service law in some parameter regimes and a three-point law in others. The distinction may depend on the traffic intensity and the amount of service-time variance. This picture is consistent with the extensive two- and three-point computations of Chen and Whitt and with their conjecture that three-point distributions are sufficient, but it is not proved by our argument.
There is thus plenty left to explore. Let us mention two remaining questions. For the fixed arrival distribution $F_0$, which core distribution $B$ solves \eqref{eq:coreproblem}? And once the service side is corrected, is $F_0$ still worst? These questions are narrower than the original joint conjecture.


\appendix
\section{Finite-support formulas and numerical details}
\label{app:numerics}

\rev{This appendix gives the finite-sum formulas and numerical error bounds used in Section~\ref{sec:numerics}. The cumulant representation is classical: \citet{AbateChoudhuryWhitt1993} derive waiting-time cumulants from Pollaczek's formula, while \citet{JanssenVanLeeuwaarden2007} use the corresponding Spitzer-type representation for cumulants of the maximum of a Gaussian random walk; see also \citet{ChenWhittCumulants} for its use in the extremal GI/GI/1 problem.}

\subsection{Spitzer formulas for the mean and higher cumulants}

\rev{Let $S_n=\sum_{i=1}^n(V_i-U_i)$ and let $W$ be the stationary waiting time. For the finite-support distributions considered here, Spitzer's transform identity can be written, for $t$ in a neighborhood of zero, as}
\[
\log \E e^{tW}
=
\sum_{n\ge1}\frac1n\left(\E e^{tS_n^+}-1\right).
\]
\rev{We first justify differentiating the series term by term. Because the increments are bounded and have negative mean, there exists $\theta>0$ such that $q=\E e^{\theta(V-U)}<1$. For $t$ in a sufficiently small neighborhood of zero and every fixed integer $j\ge1$, $x^j e^{tx}\le A_j e^{\theta x}$ for $x\ge0$. Hence}
\[
\E[(S_n^+)^j e^{tS_n^+}]\le A_j\E[e^{\theta S_n};S_n>0]\le A_jq^n,
\]
\rev{so the differentiated series is locally bounded by a convergent geometric series. We may therefore interchange differentiation and summation. For every integer $j\ge1$,}
\[
\kappa_j(W)=\sum_{n\ge1}\frac1n\E[(S_n^+)^j].
\tag{A.1}\label{eq:spitzer-cumulants}
\]
\rev{In particular, $\kappa_1(W)=\E W$ and $\kappa_2(W)=\Var(W)$. The case $j=1$ is the Spitzer series used throughout the main text.}

\subsection{Exact finite sums for the three-point and two-point distributions}

\rev{For finite-support laws, the Spitzer terms can be evaluated by conditioning on the numbers of visits to the support points. Closely related finite-support reductions are exploited in the computational work of \citet{ChenWhittAlgorithms,ChenWhittThreeTwo} and, for extremal queues under mean--MAD information, by \citet{vanEekelenHertogLeeuwaarden2022}. We spell out the sums here because in the present three-point construction they also provide a transparent finite-sum calculation. Fix $n$. For the interarrival sequence, let}
\(K_n=\#\{1\le i\le n:U_i=3/2\}.\)
\rev{Since $\Pp(U_i=3/2)=2/3$,}
\(K_n\sim\operatorname{Bin}(n,2/3), \ \sum_{i=1}^n U_i=\frac32K_n.\)

\rev{For the three-point service distribution $V_{H,d}$, let $J_n$ be the number of remote services equal to $H$. Then}
\(J_n\sim\operatorname{Bin}(n,p_H).\)
\rev{Conditional on $J_n=r$, there are $n-r$ ordinary services left. Let $M_n$ count how many of these take the upper ordinary value $1/2-c_H+d$. Then}
\(M_n\mid J_n=r\sim\operatorname{Bin}(n-r,1/2).\)
\rev{Conditional on $(J_n,M_n)=(r,m)$, the service sum is}
\begin{align*}
\sum_{i=1}^nV_i
&=rH+(n-r-m)(\tfrac12-c_H-d)+m(\tfrac12-c_H+d)\\
&=rH+(n-r)(\tfrac12-c_H-d)+2dm.
\end{align*}
\rev{Hence, conditional on $(J_n,M_n,K_n)=(r,m,k)$,}
\(S_n=rH+(n-r)(\tfrac12-c_H-d)+2dm-\frac32k.\)
\rev{Averaging over the three counts gives, for every integer $j\ge1$,}
\begin{align}
\E[(S_n^+)^j]
={}&\sum_{r=0}^n\sum_{m=0}^{n-r}\sum_{k=0}^n
\Pp(J_n=r)\Pp(M_n=m\mid J_n=r)\Pp(K_n=k) \notag\\
&\qquad\times
\left[rH+(n-r)(\tfrac12-c_H-d)+2dm-\tfrac32 k\right]_+^j.
\tag{A.2}\label{eq:finiteSpitzer}
\end{align}
\rev{Thus the waiting-time cumulants under the three-point distribution are given by}
\begin{align}
\kappa_j(W)
={}&\sum_{n\ge1}\frac1n
\sum_{r=0}^n \binom nr p_H^r(1-p_H)^{n-r}
\sum_{m=0}^{n-r}\binom{n-r}{m}2^{-(n-r)} \notag\\
&\quad\times\sum_{k=0}^n\binom nk
\left(\frac23\right)^k\left(\frac13\right)^{n-k}
\left[rH+(n-r)(\tfrac12-c_H-d)+2dm-\tfrac32k\right]_+^j.
\tag{A.3}\label{eq:threepoint-cumulants}
\end{align}
\rev{Setting $j=1$ gives the exact Spitzer formula for the mean.}

\rev{For the two-point service distribution $G_{u,H}$, write}
\(\ell_H=\frac12-\frac{1/8}{H-1/2},\ p_H^{(2)}=\frac{1/8}{(H-1/2)^2+1/8},\)
\rev{and let $J_n^{(2)}\sim\operatorname{Bin}(n,p_H^{(2)})$ count the services equal to $H$. Conditional on $(J_n^{(2)},K_n)=(r,k)$,}
\(S_n=rH+(n-r)\ell_H-\frac32k,\)
\rev{so, for every integer $j\ge1$,}
\[
\E[(S_n^+)^j]
=
\sum_{r=0}^n\sum_{k=0}^n
\Pp(J_n^{(2)}=r)\Pp(K_n=k)
\left[rH+(n-r)\ell_H-\frac32k\right]_+^j.
\]
\rev{Consequently,}
\[
\kappa_j(W)
=
\sum_{n\ge1}\frac1n
\sum_{r=0}^n\sum_{k=0}^n
\Pp(J_n^{(2)}=r)\Pp(K_n=k)
\left[rH+(n-r)\ell_H-\frac32k\right]_+^j.
\tag{A.4}\label{eq:twopoint-cumulants}
\]
\rev{Again, $j=1$ is the mean and $j=2$ is the variance.}

\subsection{Reducing the arrival sum}

\rev{The numerical code avoids evaluating the innermost sum over $k$ term by term. For a fixed service sum $s$, define}
\(m(s)=\max\{k\in\{0,\ldots,n\}:\tfrac32k<s\},\) with $m(s)=-1$ if the set is empty.
\rev{Then, with $K_n\sim\operatorname{Bin}(n,2/3)$,}
\begin{align*}
\E[(s-\tfrac32K_n)^+]
&=s\Pp(K_n\le m(s))-\frac32\E[K_n;K_n\le m(s)]\\
&=sC_n(m(s))-nC_{n-1}(m(s)-1),
\end{align*}
\rev{where $C_j$ is the cdf of a $\operatorname{Bin}(j,2/3)$ random variable, with $C_j(t)=0$ for $t<0$. The second equality uses the standard truncated-binomial identity}
\(\E[K_n;K_n\le m] =n\frac23\,\Pp(\operatorname{Bin}(n-1,2/3)\le m-1).\)
\rev{This is the formula used in the code. It reduces the three-point calculation to sums over the service counts $r$ and $m$; the arrival contribution is obtained directly from binomial cdfs.}

\subsection{Certified truncation bounds}

\rev{For large $H$, the probability of the large service value is small. Write $J_n$ for the remote count under either law. The code sums only over counts $r\le r_{\max}$ and bounds the omitted terms. Since every service time is at most $H$,}
\(S_n^+\le \sum_{i=1}^nV_i\le nH.\)
\rev{Therefore the omitted contribution to the $n$th Spitzer term is at most}
\(\frac1n\E[S_n^+;J_n>r_{\max}] \le H\Pp(J_n>r_{\max}).\)
\rev{Summing this bound over the computed horizons gives the reported error from omitted large-service counts.}

\rev{The infinite tail of Spitzer's series is also bounded analytically. Choose $\theta>0$ such that}
\(q=\E e^{\theta(V-U_0)}<1.\)
\rev{Independence of the increments gives $\E e^{\theta S_n}=q^n$. Since}
\(x^+\le \frac{e^{\theta x}}{e\theta},\)
\rev{we obtain}
\(\E[S_n^+]\le \frac{q^n}{e\theta}.\)
\rev{Hence}
\begin{equation}
\begin{aligned}
\sum_{n>N}\frac1n\E[S_n^+]
&\le \frac1{e\theta}\sum_{n>N}\frac{q^n}{n}\\
&\le \frac{q^{N+1}}{e\theta(N+1)(1-q)}.
\end{aligned}
\tag{A.5}\label{eq:spitzertail}
\end{equation}
\rev{For all finite rows in Table~\ref{tab:allnumerics}, the evaluated sum of the two truncation bounds is below $1.4\times10^{-9}$ for either law (with $r_{\max}=4$ at $H=1000$). This does not bound floating-point rounding error.}

\paragraph{Exact rational certificate at $H=100$.}
For the three-point law, substitution in the increasing left side of \eqref{eq:pH} gives $12547849/10^{12}<p_H<12547850/10^{12}$ and hence $c_H<1248527/10^9$. In \eqref{eq:threepoint-cumulants} with $j=1$, retain $n\le300$, $r\le1$, replace $p_H$ and $1-p_H$ by their respective rational lower bounds and $c_H$ by its upper bound. Rounding each horizon's contribution down to a multiple of $10^{-12}$ yields $0.414027995765$.
For the two-point law, $p_H^{(2)}=1/79203$ and $\ell_H=397/796$. Sum \eqref{eq:twopoint-cumulants} up to $N=600$, $r_{\max}=4$, rounding each horizon's contribution up to a multiple of $10^{-12}$. The omitted-count bound is at most $H\binom{601}{6}(p_H^{(2)})^5$, by the fifth binomial factorial moment. With $\theta=1/20$, use $e^{1/40}<513/500$, $e^5<149$ and $e^{-3/40}<116/125$ (by the exponential series or Taylor bounds) to obtain $q<49/50$; using $1/e<1$ in \eqref{eq:spitzertail} gives a rational upper bound on the infinite tail. The sum is below $0.41333$. All comparisons, including $\sqrt3/6+1/8<0.413676$ by squaring, are verified with integer arithmetic in the reproduction code.

\subsection{Pollaczek quadrature details}

\rev{For the independent calculation based on \eqref{eq:pollaczek}, we follow the contour approach of \citet{AbateChoudhuryWhitt1993}; related numerical methods are discussed by \citet{BoonJanssenLeeuwaarden2023,BoonJanssenLeeuwaardenTimmerman2019}. We follow the logarithm continuously along the contour by unwrapping the phase of $1-\phi(-z)$. The large service value contributes a factor $e^{-iyH}$ with oscillation period $2\pi/H$, so the mesh is refined on the $1/H$ scale. For $H=1000$, the mesh width is about $2.62\times10^{-4}$ and the integral is truncated at $y=2000$. These Pollaczek values provide an independent numerical check.}

\rev{The same contour gives the higher cumulants used below. For every integer $j\ge1$ for which the integral exists,}
\[
\kappa_j(W)=\frac{(-1)^j j!}{\pi}\int_0^\infty
\operatorname{Re}\left\{\frac{\log(1-\phi(-z))}{z^{j+1}}\right\}\,dy,
\qquad z=-\eta/2+iy.
\tag{A.6}\label{eq:pollaczek-cumulants}
\]
\rev{For $j=1$ this is \eqref{eq:pollaczek}.}

\subsection{Finite-support values and higher cumulants}

\rev{Table~\ref{tab:allnumerics} gives the finite-$H$ values used in Figure~\ref{fig:gapH}, together with the second and third waiting-time cumulants. For the third order,}
\(\kappa_3(W)=\E[(W-\E W)^3],\)
\rev{the third central moment. Formula~\eqref{eq:spitzer-cumulants} gives an exact Spitzer representation for these cumulants. The variance and third-cumulant values in the table were computed from the Pollaczek contour formula~\eqref{eq:pollaczek-cumulants}; these are numerical quadrature values. For the mean, we report the values under both methods. Both service distributions have $\E V=1/2$ and $\Var(V)=1/8$ for every displayed finite $H$.}

\rev{The difference between the two mean columns is the gap plotted in Figure~\ref{fig:gapH}: it is small and becomes positive only for sufficiently large $H$. By contrast, the second and third cumulants are lower for the three-point distribution throughout the displayed range, and the differences grow with $H$. This agrees with the distinction discussed in Section~\ref{sec:discussion}: the split can exploit a random-walk sum that is exactly zero for the mean, while the higher cumulants continue to favor the two-point distribution. The higher cumulants diverge as $H\to\infty$, so the last row has no finite limits for them.}

\section*{Acknowledgments}
I thank Onno Boxma for careful proofreading and helpful comments, and Tim van Eck and Pieter Kleer for discussions on the role of dispersion in robust optimization that helped motivate this work. Generative AI (GPT-5.6) assisted with numerical coding.

\clearpage
\printbibliography
\clearpage
\begin{table}[h]
\centering
\caption{Finite-$H$ numerical values for $d=1/36$. Spitzer and Pollaczek both report the actual mean waiting times for the two-point and three-point service laws. Panel B shows that, while the three-point perturbation eventually raises the mean, it lowers the variance and third central moment throughout this range.}
\label{tab:allnumerics}
\smallskip
\textit{Panel A. Mean waiting times}\par
\smallskip
\begin{tabular}{r rr rr}
\toprule
& \multicolumn{2}{c}{Spitzer mean} & \multicolumn{2}{c}{Pollaczek mean}\\
$H$ & two-point & three-point & two-point & three-point\\
\midrule
10 & 0.4096666 & 0.4094142 & 0.4096667 & 0.4094142\\
30 & 0.4124309 & 0.4130873 & 0.4124309 & 0.4130872\\
100 & 0.4133107 & 0.4144434 & 0.4133113 & 0.4144434\\
300 & 0.4135545 & 0.4148248 & 0.4135514 & 0.4148248\\
1000 & 0.4136390 & 0.4149573 & 0.4136392 & 0.4149571\\
\midrule
$\infty$ & 0.4136751 & 0.4150139 & -- & --\\
\bottomrule
\end{tabular}
\par\medskip
\textit{Panel B. Higher cumulants}\par
\smallskip
\begin{tabular}{r rr rr}
\toprule
& \multicolumn{2}{c}{$\Var(W)$} & \multicolumn{2}{c}{$\kappa_3(W)$}\\
$H$ & two-point & three-point & two-point & three-point\\
\midrule
10 & 1.098513 & 1.093897 & 7.0603 & 7.0199\\
30 & 2.764493 & 2.749628 & 57.6862 & 57.3334\\
100 & 8.597573 & 8.546735 & 628.6241 & 624.7469\\
300 & 25.264166 & 25.110459 & 5634.8741 & 5600.0942\\
1000 & 83.597474 & 83.083689 & 62531.7492 & 62145.7540\\
\midrule
$\infty$ & -- & -- & -- & --\\
\bottomrule
\end{tabular}
\end{table}
\end{document}